\documentclass[11pt]{amsart}
\usepackage{amsmath,amsfonts,amssymb,amsthm,amstext}
\usepackage{mathtools,needspace}
\usepackage[hidelinks]{hyperref}
\makeatletter
\@ifundefined{subjclassname@2020}{%
  \@namedef{subjclassname@2020}{\textup{2020} Mathematics Subject Classification}%
}{}
\makeatother
\newtheorem{theorem}{Theorem}
\newtheorem{lemma}{Lemma}[section]
\theoremstyle{definition}
\newtheorem{definition}{Definition}[section]
\newtheorem{remark}{Remark}[section]
\numberwithin{equation}{section}
\newcommand{\C}{\mathbb C}
\newcommand{\muN}{\mu_{\mathrm N}}
\newcommand{\proofstep}[1]{\par\medskip\Needspace{4\baselineskip}\noindent\textbf{#1}\par\nobreak\noindent\ignorespaces}

\begin{document}

\title[Polynomial uniqueness and non-uniqueness of six-point sharing]%
{Polynomial Uniqueness of Degree Six and the\\
Non-Uniqueness of Six-Point Sets for\\
Meromorphic Functions}

\author{J. Zhang, D. H. Zhao and L. W. Liao}
\address{School of Mathematics, China University of Mining and Technology,
\mbox{Xuzhou} 221116, P. R. China, ORCID:
\href{https://orcid.org/0000-0003-1924-768X}{0000-0003-1924-768X}}
\email{zhangjie1981@cumt.edu.cn}

\address{School of Mathematics, Nanjing University, Nanjing 210093,
P. R. China, ORCID:
\href{https://orcid.org/0009-0009-7781-4401}{0009-0009-7781-4401}}
\email{donghaizhao2021@163.com}

\address{School of Mathematics, Nanjing University, Nanjing 210093,
P. R. China, ORCID:
\href{https://orcid.org/0000-0002-3337-5146}{0000-0002-3337-5146}}
\email{maliao@nju.edu.cn}

\date{}

\begin{abstract}
We prove two results concerning the uniqueness of meromorphic functions.
First, we show that six is the minimum degree of a polynomial that is both
non-critically injective and a uniqueness polynomial for meromorphic
functions, and we provide an explicit degree-six example all of whose
zeros are simple. Second, we prove that no six-element set of complex
numbers can be a unique range set for meromorphic functions.
\end{abstract}

\maketitle
\thispagestyle{empty}
\setcounter{page}{1}

\section{Introduction and main results}\label{sec:introduction}

Denote by $\C$ the whole complex plane and by $\C[z]$ the ring of polynomials
in $z$ with complex coefficients. By a meromorphic function we mean a
function that is holomorphic on $\C$ except at its poles. The equality
$f=g$ means that $f(z)=g(z)$ for all $z\in\C$. For the definition and
basic properties of the Nevanlinna characteristic function $T(r,f)$ of a
meromorphic function $f$, we refer the reader to \cite{Laine-book,YY-book}; for a
detailed treatment of the uniqueness theory of meromorphic functions,
including shared values, see the monograph \cite{YY-book}.

\Needspace{4\baselineskip}
\begin{definition}\label{def:critical}
Let $P$ be a nonconstant polynomial. A point $a\in\C$ is called a critical
point if $P'(a)=0$, and $P(a)$ is called the corresponding critical value.
The polynomial is critically injective if and only if distinct critical
points always have distinct values.
\end{definition}

For example, the polynomial $P(z)=z^3-3z$ has critical points that are
$z_1=1$ and $z_2=-1$, with corresponding critical values $P(1)=-2$ and
$P(-1)=2$, respectively. Since these critical values are distinct, $P$ is
critically injective.

\Needspace{4\baselineskip}
\begin{definition}\label{def:ncip}
We say that $P$ is non-critically injective, abbreviated as NCIP, if
there exist distinct $a,b\in\C$ such that $P'(a)=P'(b)=0$ and $P(a)=P(b)$.
\end{definition}

To illustrate, consider the polynomial $P(z)=z^2{(z-1)}^2$. Its critical
points include $z_1=0$ and $z_2=1$, which share the common critical
value $0$. Hence this polynomial is non-critically injective.

\Needspace{4\baselineskip}
\begin{definition}\label{def:upm}
One polynomial is called a uniqueness polynomial for meromorphic functions,
abbreviated UPM, if for any nonconstant meromorphic functions $f$ and $g$,
\[
 P(f)=P(g)\Longrightarrow f=g.
\]
\end{definition}

To disprove this property, one must give two distinct nonconstant
meromorphic functions with equal compositions.

\Needspace{4\baselineskip}
\begin{definition}\label{def:ursm}
Let $S\subset\C$ be a finite point set, and let $f$ be a nonconstant
meromorphic function. Define the multi-set
\[
 E_f(S)=\bigcup_{a\in S}\{z\mid f(z)-a=0\},
\]
where a zero of $f(z)-a$ of multiplicity $m$ appears exactly $m$ times in
$E_f(S)$. If $E_f(S)=E_g(S)$, then $f$ and $g$ are said to share the set
$S$ counting multiplicities (CM). Let $w_h(S;z_0)$ be the zero order of
$h-a$ if $h(z_0)=a\in S$; otherwise put $w_h(S;z_0)=0$, including at
poles of $h$. Then $f,g$ share $S$ CM if and only if
\[
 w_f(S;z_0)=w_g(S;z_0),\qquad \forall z_0\in\C.
\]
The set $S$ such that, for any two nonconstant meromorphic functions $f$
and $g$, the condition $E_f(S)=E_g(S)$ implies $f=g$, is called a unique
range set for meromorphic functions, abbreviated URSM.
\end{definition}

Let $P$ be a polynomial having only simple zeros, and let $S$ be its zero
set. The identity
\[
 P(f)=P(g)\ \Longrightarrow\ E_f(S)=E_g(S),
\]
but the converse need not hold in general. For example, let $P(z)=z^2-1$,
$S=\{-1,1\},$ and $f(z)=e^z$, $g(z)=e^{-z}.$ Then $f$ and $g$ share the
points $-1,1$ CM, but $f^2-1\ne g^2-1$.

If $z_0\in E_f(S)\cap E_g(S)$, then $f(z_0)$ and $g(z_0)$ are elements
of $S$, which are not necessarily equal; however, the corresponding
multiplicities are the same. These notions of unique range sets were
introduced primarily to address the well-known Gross Problem \cite{Gross1977},
which asks for one or two finite sets such that two entire functions
sharing these sets CM must be identical. The minimum URSM cardinality
problem is a related problem that subsequently developed \cite{Pakovich2011}.
For example, \cite{LiYang1995} provides a specific URSM:
\[
 S=\left\{z:z^n+az^{n-m}+b=0\ \text{(no multiple roots)}\right\},
\]
where $a\ne0$, $b\ne0$, $m\ge2,n>2m+10$, $n$ and $n-m$ are co-prime.
Frank-Reinders \cite{FrankReinders1998} found a URSM of 11 elements:
\[
 S=\left\{z:\frac{(n-1)(n-2)}{2}z^n-n(n-2)z^{n-1}
          +\frac{(n-1)n}{2}z^{n-2}-c=0\right\},
\]
where $n\ge11$ and $c\ne0,1$.

It is conjectured that the lower bound for the cardinality of a URSM
lies in the interval [6, 11].

\Needspace{4\baselineskip}
\begin{definition}\label{def:minimal-degree}
Let $\muN$ denote the minimum degree of a polynomial that is both NCIP and UPM:
\[
 \muN=\min\{\deg P:P\in\C[z]\text{ is both NCIP and a UPM}\}.
\]
\end{definition}

Earlier work on this problem includes \cite{AnWangWong2004,Fujimoto2003}. More recently,
Basak and Mallick \cite[Example 4.4]{BasakMallick2025} gave an example
\[
 P(z)=\frac{z^6}{6}-\left(\frac{6}{5}+\frac{2i}{5}\right)z^5
 +\left(\frac{5}{2}+3i\right)z^4-\frac{22i}{3}z^3
 -\left(\frac{11}{2}-6i\right)z^2+6z,
\]
where $P'(z)=(z-i)^2(z-1)(z-2)(z-3)$, showing that such polynomials do
exist, and they also conjectured that the smallest degree of a polynomial
that is both NCIP and UPM is six.

\Needspace{5\baselineskip}
\begin{remark}[The exclusion of degrees at most four for $\muN$]\label{rem:1.1} Degrees at most four
can be ruled out directly as follows.

For degree at most three, no NCIP polynomial exists. In fact, two
distinct critical points $a,b$ with $P(a)=P(b)$ would give two distinct
zeros of $P(z)-P(a)$, each of order at least two, which is impossible.

For degree four, every NCIP polynomial has the form $P(z)=A(z-a)^2(z-b)^2+B,\ A\ne0,\ a\ne b.$ It satisfies $P(a+b-z)=P(z)$. Thus, the distinct
nonconstant meromorphic functions $f(z)=z$ and $g(z)=a+b-z$ satisfy
$P(f)=P(g)$, so $P$ is not a UPM.
\end{remark}

Therefore, the remaining task in their conjecture is to exclude every
fifth-degree NCIP polynomial. \cite[Theorem 3.9]{BasakMallick2025} gives a partial
result for certain fifth-degree polynomials under additional hypotheses,
but it concerns degree five only and does not cover all fifth-degree NCIP
polynomials. In the present paper, we remove these additional hypotheses
and treat all fifth-degree NCIP polynomials, thereby completing the
exclusion of every degree at most five. Combined with the explicit
degree-six example below, this establishes the following theorem.

\Needspace{12\baselineskip}
\begin{theorem}\label{thm:1}
The minimum degree of a polynomial that is both NCIP and UPM is
$\boxed{\muN=6}$. More precisely:
\begin{enumerate}
\item Every NCIP polynomial of degree at most five fails to be a UPM.
\item The polynomial
\[
 P(z)=z^3(z-1)^2(z+2)+1
\]
is both NCIP and UPM, with all its zeros simple.
\end{enumerate}
\end{theorem}

Thus, the minimum degree remains six if all polynomial zeros are required
to be simple. Theorem \ref{thm:1} completes the polynomial aspect of the
problem: among polynomials that are both NCIP and UPM, the smallest
possible degree is six. In other words, for such a polynomial $P$, the
composition $P(f)$ uniquely determines the nonconstant meromorphic
function $f$. A natural counterpart is to replace the composition $P(f)$
by the weaker condition that two functions share a finite set $S$
counting multiplicities.

Therefore, we turn to the following question: does there exist a set of
six distinct complex numbers that is a unique range set for nonconstant
meromorphic functions? The following theorem answers this question in
the negative.

\Needspace{8\baselineskip}
\begin{theorem}\label{thm:2}
Let $S\subset\C$ be a set containing exactly six distinct numbers. Then
there exist distinct nonconstant meromorphic functions $f$ and $g$ on
$\C$ such that
\[
 E_f(S)=E_g(S).
\]
So no such set $S$ is a unique range set for meromorphic functions on $\C$.
\end{theorem}

Consequently, combining Theorem~\ref{thm:2} with the known exclusion of
URSM of cardinality at most five, we obtain, the lower bound for its
cardinality lies in the interval [7, 11].

\section{Lemmas}\label{sec:lemmas}

\Needspace{5\baselineskip}
\begin{lemma}\label{lem:2.1}
\cite{Laine-book,YY-book} Let $f$ be a non-constant meromorphic function and
\[
 R(z,f)=\frac{P(z,f)}{Q(z,f)},
\]
where $P(z,f)=\sum\limits_{k=0}^{m}a_k f^k$ and
$Q(z,f)=\sum\limits_{j=0}^{n}b_j f^j$ are two mutually prime
polynomials in $f$ with meromorphic coefficients, and
$a_m\not\equiv 0,b_n\not\equiv 0$. If the coefficients
$a_k,b_j$, $k=0,\cdots,m,j=0,\cdots,n$, all are small functions of $f$,
then
\[
 T\left(r,R(z,f)\right)=\max\{m,n\}T(r,f)+S(r,f).
\]
\end{lemma}

\Needspace{5\baselineskip}
\begin{lemma}\label{lem:2.2}
\cite[pp.~475--476]{WhittakerWatson2021} Let $D\in\C[z]$ have degree three or four and
only simple zeros. If $c$, $v_0\in\C$ satisfy $v_0^2=D(c)\ne 0$, there is a meromorphic
$w$ on $\C$ with
\[
 {(w')}^2=D(w),\ w(0)=c,\quad w'(0)=v_0.
\]
\end{lemma}

This lemma is standard in elliptic function theory \cite{Ahlfors}. The algebraic curve
${(w')}^2=D(w)$, compactified by adding points at infinity, is a compact Riemann
surface of genus one when $D(z)$ only has simple zeros. The condition
$v_0\ne 0$ means that $(c,v_0)$ is not a branch point, guaranteeing a unique local
solution by the inverse function theorem. Globally, the solutions can be
expressed explicitly via the Weierstrass $\wp$ function.

\Needspace{5\baselineskip}
\begin{lemma}\label{lem:2.3}
Let $D\in\C[z]$ be nonzero with $\deg D\le 4$. Choose $c,v_0\in\C$
with $v_0^2=D(c)\ne 0$. Then there is a nonconstant meromorphic function $w$
on $\C$ satisfying
\[
 {(w')}^2=D(w),\quad w(0)=c,\quad w'(0)=v_0.
\]
\end{lemma}

\begin{proof}
\proofstep{Case 1. $D$ has degree at most two.}
Let $D(w)=aw^2+bw+d$, where $a,b,d$ are constants. Then ${(w')}^2=aw^2+
bw+d$; differentiating this equation gives
\begin{equation}\label{eq:2.1}
 w''=aw+\frac{b}{2},\quad w(0)=c,\quad w'(0)=v_0\ne 0.
\end{equation}
By standard ODE theory \cite{Teschl}, any linear differential equation with constant
coefficients always admits entire function solutions. Thus \eqref{eq:2.1} has a unique
entire solution $w$. Taking the derivative yields
\[
 \Big({(w')}^2-D(w)\Big)'=2w'(w''-aw-\frac{b}{2})=0,
\]
which, together with the initial condition
\[
 \big(w'(0)\big)^2-D(w(0))=v_0^2-D(c)=0,
\]
implies that ${(w')}^2-D(w)=0$. Thus $w$ is the desired solution.

\proofstep{Case 2. $D$ has degree three or four.}
If $D$ has degree three or four and only simple zeros, Lemma~\ref{lem:2.2} gives the
assertion directly.

If $D$ has degree three or four and a multiple zero, say $r$, with multiplicity
$k\ge 2$, then $D(r)=D'(r)=0$. Since $D(c)\ne 0$, we clearly have $c\ne r$. By
making the fractional linear transformation $w=r+1/u$, we define
\begin{equation}\label{eq:2.2}
 Q(u)=u^4D\left(r+\frac{1}{u}\right),\qquad c_1=\frac{1}{c-r},\qquad v_1=-\frac{v_0}{(c-r)^2}.
\end{equation}
Since the constant and linear terms in the Taylor expansion of $D$ at point $r$
vanish, $Q$ is a nonzero polynomial in $u$ of degree $4-k\le 2$. Furthermore,
\[
 Q(c_1)=\frac{D(c)}{(c-r)^4}=v_1^2\ne 0.
\]
The preceding case guarantees an entire $u$ such that $(u')^2=Q(u)$ with
$u(0)=c_1$ and $u'(0)=v_1$. Then $w=r+1/u$ is meromorphic on $\C$, and it
follows from \eqref{eq:2.2} that
\[
 (w')^2=\frac{(u')^2}{u^4}=\frac{Q(u)}{u^4}=D\left(r+\frac{1}{u}\right)=D(w).
\]
Its initial values are $w(0)=r+1/u(0)=c$ and
$w'(0)=-u'(0)/u^2(0)=-v_1/c_1^2=v_0$.

In every case, $w'(0)=v_0\ne 0$ ensures that the solution $w$ is nonconstant.
\end{proof}

\Needspace{5\baselineskip}
\begin{lemma}\label{lem:2.4}
\cite[Theorem~3.4]{BasakMallick2025} Let $P$ be a polynomial with only simple zeros.
Suppose
\[
 P'(z)=\kappa(z-a_0)^2(z-a_1)(z-a_2)(z-a_3),\ \kappa\ne 0,
\]
where the four points $a_0,a_1,a_2,a_3$ are distinct. Suppose $P(a_0)=P(a_1)$ and
the three numbers $P(a_0),P(a_2),P(a_3)$ are pairwise distinct. Then $P$ is a
UPM.
\end{lemma}

\Needspace{9\baselineskip}
\section{Proof of Theorem \ref{thm:1}}\label{sec:proof1}

\subsection{Proof of conclusion (i)}

\begin{proof}
Let $P(z)$ be an NCIP with distinct critical points $a,b$, sharing the
same critical value $v:=P(a)=P(b)$. Having explained in the preceding
remark \ref{rem:1.1}, it remains to consider NCIP polynomials of degree five,
we now turn our attention to the case of degree 5. There exists a number
$d\in\C$ ($d$ may equal $a$ or $b$) satisfying
\begin{equation}\label{eq:3.1}
 P(z)-v=A_0(z-a)^2(z-b)^2(z-d),
\end{equation}
where $A_0$ is a nonzero constant. By introducing the parameters
\[
 c=\frac{a+b}{2},\qquad \delta=\frac{b-a}{2},\qquad \nu=\frac{2d-a-b}{b-a},
\]
we apply the change of variable
\begin{equation}\label{eq:3.2}
 L(z)=c+\delta z.
\end{equation}
Clearly $\delta\ne0$, and we have $L(-1)=a,\ L(1)=b,\ L(\nu)=d.$
More explicitly, this yields the relations
\begin{equation}\label{eq:3.3}
 L(z)-a=\delta(z+1),\ L(z)-b=\delta(z-1),\ L(z)-d=\delta(z-\nu).
\end{equation}
Substituting \eqref{eq:3.3} into \eqref{eq:3.1} gives
\begin{equation}\label{eq:3.4}
 P(L(z))=v+A_0\delta^5 Q_\nu(z),
\end{equation}
where
\[
 Q_\nu(z)=(z^2-1)^2(z-\nu).
\]
Consequently, it suffices to construct distinct, nonconstant meromorphic
functions $f$ and $g$ satisfying $Q_\nu(f)=Q_\nu(g)$, since the compositions
$L(f),L(g)$ will then provide the required pair for $P$ by \eqref{eq:3.4}.

We first establish the algebraic identities used in the construction. For a
complex variable $z$, let
\[
 J(z)=1+z+z^2+z^3+z^4,
\]
and then define
\begin{align*}
 D_\nu(z)&=J(z)+\nu^2 z(z+1)^2\\
 &=1+(1+\nu^2)z+(1+2\nu^2)z^2+(1+\nu^2)z^3+z^4.
\end{align*}
For two complex variables $s,t$, we define
\[
 E_\nu(s,t)=J(t)s^2+2\nu(1+t+t^2)s+\nu^2-1.
\]
Expanding the squares gives the first identity
\begin{equation}\label{eq:3.5}
\begin{split}
 &(1-t)E_\nu(s,t)\\
 &=(1-t^5)s^2+2\nu(1-t^3)s+(\nu^2-1)(1-t)\\
 &=(\nu+s)^2-1-t\bigl[(\nu+t^2s)^2-1\bigr].
\end{split}
\end{equation}
Furthermore, a direct calculation leads to the second identity
\begin{align*}
 J(t)E_\nu(s,t)
 &=J(t)\,\bigl[J(t)s^2+2\nu(1+t+t^2)s+\nu^2-1\bigr]\\
 &=J(t)^2s^2+2\nu J(t)(1+t+t^2)s+\nu^2J(t)-J(t)\\
 &=\left[J(t)s+\nu(1+t+t^2)\right]^2-\nu^2(1+t+t^2)^2+\nu^2J(t)-J(t)\\
 &=\left[J(t)s+\nu(1+t+t^2)\right]^2+\nu^2\,\bigl[J(t)-(1+t+t^2)^2\bigr]-J(t)\\
 &=\left[J(t)s+\nu(1+t+t^2)\right]^2+\nu^2\,\bigl(-t-2t^2-t^3\bigr)-J(t)\\
 &=\left[J(t)s+\nu(1+t+t^2)\right]^2-\nu^2t(t+1)^2-J(t)\\
 &=\left[J(t)s+\nu(1+t+t^2)\right]^2-\bigl[J(t)+\nu^2t(t+1)^2\bigr]\\
 &=\left[J(t)s+\nu(1+t+t^2)\right]^2-D_\nu(t),
\end{align*}
that is,
\begin{equation}\label{eq:3.6}
 J(t)E_\nu(s,t)=\left[J(t)s+\nu(1+t+t^2)\right]^2-D_\nu(t).
\end{equation}
The polynomial $D_\nu$ has degree four and satisfies $D_\nu(0)=1$.
The construction in Lemma \ref{lem:2.3} provides a nonconstant meromorphic
function $w$ satisfying
\[
 (w')^2=D_\nu(w),
\]
subject to the initial conditions $w(0)=0,\ w'(0)=1$.

We choose a sign $\varepsilon\in\{1,-1\}$ so that $\varepsilon\ne\nu$,
as one of these two choices always works, and define
\begin{equation}\label{eq:3.7}
 \hat{s}=\frac{\varepsilon w'-\nu(1+w+w^2)}{J(w)}.
\end{equation}
This allows us to construct a pair $(f,g)$ of meromorphic functions, where
\begin{equation}\label{eq:3.8}
 f=\nu+\hat{s},\qquad g=\nu+w^2\hat{s}.
\end{equation}
Substituting the initial conditions $w(0)=0,\ w'(0)=1$ into \eqref{eq:3.8}
yields $f(0)=\varepsilon$ and $g(0)=\nu$. Since $w$ is a nonconstant
meromorphic function, the denominator satisfies $J(w)\ne0$ clearly, which
implies that $\hat{s},f,g$ all are meromorphic on the whole plane.
Here we claim that $\hat{s}$ must be nonconstant; assuming otherwise leads
to a contradiction:\\
if $\hat{s}=0$ then
\[
 \varepsilon w'=\nu(1+w+w^2),
\]
however the given initial conditions $w(0)=0,\ w'(0)=1$ would force
$\varepsilon=\nu$, conflicting with our choice of $\varepsilon\ne\nu$;\\
if $\hat{s}$ is a nonzero constant, then \eqref{eq:3.7} leads to
\[
 \varepsilon w'=\nu(1+w+w^2)+\hat{s}J(w),
\]
from which Lemma \ref{lem:2.1} infers
\[
 4T(r,w)=T(r,w')+S(r,w)\le 2T(r,w)+S(r,w),
\]
which is an immediate contradiction.

Therefore, $\hat{s}$, and hence $f$, is also a nonconstant meromorphic
function. A zero of the denominator results in at most a pole or a removable
singularity, the latter meaning that the function extends holomorphically
across that point. From the definition in \eqref{eq:3.7}, we see that
\begin{equation}\label{eq:3.9}
 J(w)\hat{s}+\nu(1+w+w^2)=\varepsilon w'.
\end{equation}
After replacing the arbitrary parameters $s,t$ in \eqref{eq:3.6} with
$\hat{s},w$ from \eqref{eq:3.7} and substituting~\eqref{eq:3.9} into
\eqref{eq:3.6}, we get
\begin{align*}
 J(w)E_\nu(\hat{s},w)
 &=\left[J(w)\hat{s}+\nu(1+w+w^2)\right]^2-D_\nu(w)\\
 &={(\varepsilon w')}^2-D_\nu(w)\\
 &=0,
\end{align*}
which forces $E_\nu(\hat{s},w)=0$. Similarly after replacing the arbitrary
parameters $s,t$ with $\hat{s},w$, identity \eqref{eq:3.5} now gives
\begin{equation}\label{eq:3.10}
 f^2-1=(\nu+\hat{s})^2-1=w\bigl[(\nu+w^2\hat{s})^2-1\bigr]=w(g^2-1).
\end{equation}
Meanwhile, the definition in \eqref{eq:3.8} directly gives
\begin{equation}\label{eq:3.11}
 g-\nu=w^2\hat{s}=w^2(f-\nu).
\end{equation}
Combining \eqref{eq:3.10}--\eqref{eq:3.11} yields
\begin{align*}
 Q_\nu(f)&=\left(f^2-1\right)^2(f-\nu)\\
 &=w^2\left(g^2-1\right)^2(f-\nu)\\
 &=\left(g^2-1\right)^2(g-\nu)\\
 &=Q_\nu(g).
\end{align*}
By \eqref{eq:3.4}, we obtain $P(L(f))=P(L(g)).$

It follows that $Q_\nu(f)=Q_\nu(g)$, which implies that $f$ and $g$ must
be either simultaneously constant or simultaneously nonconstant. Since $f$
is nonconstant, so is $g$.

Hence, the only remaining task is to verify that the constructed pair $(f,g)$
has distinct elements, a fact that is evident from $f(0)=\varepsilon$ and
$g(0)=\nu\ne\varepsilon$. As $\delta\ne0$, the compositions $L(f)$ and
$L(g)$ are likewise distinct and nonconstant, thereby providing a
counterexample to the uniqueness of $P$.

This construction covers the cases $d=a$ and $d=b$, or equivalently,
$\nu=-1$ and $\nu=1$ respectively, so $\muN\ge6$.
\end{proof}

\Needspace{9\baselineskip}
\subsection{One degree-six example (ii).}

\begin{proof}
Recall the polynomial

\[
 P(z)=z^3(z-1)^2(z+2)+1,
\]
whose derivative is given by
\[
 P'(z)=6z^2(z-1)(z^2+z-1).
\]
By defining $\alpha_-=(-1-\sqrt{5})/2$ and $\alpha_+=(-1+\sqrt{5})/2$
as the two roots of the quadratic factor $z^2+z-1$, it follows that the four
critical points of $P(z)$, namely $0,1,\alpha_-,\alpha_+$ all are distinct.

The polynomial identity
\[
 P(z)-(5z-2)=(z^2+z-1)(z^4-z^3-z^2+2z-3)
\]
gives $P(\alpha_\pm)=5\alpha_\pm-2$. Consequently, $P(0)=P(1)=1$ and
\[
 P(\alpha_-)=\frac{-9-5\sqrt{5}}{2}<0<1<
 \frac{-9+5\sqrt{5}}{2}=P(\alpha_+).
\]
Thus the three critical values $1,P(\alpha_-),P(\alpha_+)$ are distinct.
If $P$ had a repeated zero $z_0$, then we would have $P(z_0)=P'(z_0)=0$,
which means that $z_0$ would be a critical point with a critical value of
zero. However, since none of the critical values is zero, this contradiction
proves that all zeros of $P$ must be simple. Now all the assumptions of
Lemma \ref{lem:2.4} hold with
\[
 (a_0,a_1,a_2,a_3)=(0,1,\alpha_-,\alpha_+),\qquad \kappa=6.
\]
Hence $P$ is a UPM. Since $P(0)=P(1)$, it is NCIP; this establishes both the
bound $\muN\le6$ and the claim that all zeros are simple, which, together
with the previously proved lower bound, yields the final result $\muN=6$.
\end{proof}

\Needspace{9\baselineskip}
\section{Proof of Theorem \ref{thm:2}}\label{sec:thm2}

\begin{proof}
Let $S=A\cup B$, where $A$ and $B$ are disjoint sets, each containing
three elements. Define the rational function

\[
 R(z)=\frac{A_0(z)}{B_0(z)},
\]
where
\[
 A_0(z)=\prod_{a\in A}(z-a),\quad B_0(z)=\prod_{b\in B}(z-b).
\]
These $A_0,B_0$ are monic polynomials of degree three with only simple zeros
and no common zeros.

First of all, we wish to construct two distinct nonconstant meromorphic
functions $f$ and $g$ such that $R(f)=R(g)$. To this end, define
\begin{equation}\label{eq:4.1}
 H(x,y)=\frac{F(x,y)}{x-y},
\end{equation}
where
\begin{equation}\label{eq:4.2}
 F(x,y)=A_0(x)B_0(y)-A_0(y)B_0(x).
\end{equation}
The quotient $H(x,y)$ is a polynomial in $x$ and $y$, since $F(x,x)=0$. Because
$F(x,y)$ has degree at most three in each variable, division by $x-y$ leaves a
polynomial of degree at most two in each variable. Thus we may write
\begin{equation}\label{eq:4.3}
 H(x,y)=p(x)y^2+q(x)y+r(x),
\end{equation}
where $p(x)=B_0(x)-A_0(x)\not\equiv 0$, and each of the polynomial coefficients
$p(x),q(x),r(x)$ has degree at most two in $x$.
Let
\[
 D=q^2-4pr.
\]
If $D\ne 0$, then clearly $D$ has degree at most four, so by choosing $c,v_0$ with
$v_0^2=D(c)\ne 0$, Lemma~\ref{lem:2.3} gives a nonconstant meromorphic $f$ satisfying
\[
 (f')^2=D(f)
\]
subject to $f(0)=c$ and $f'(0)=v_0$. In this case, we choose $w=f'$.

If $D=0$, we choose $w=0$, and we may take $f$ to be any nonconstant
meromorphic function we like, for example, $f(z)=z$.

Thus $w^2=D(f)$ in both cases. Clearly $p(f)$ is a nonzero meromorphic
function, then we can define the meromorphic function
\begin{equation}\label{eq:4.4}
 g=\frac{w-q(f)}{2p(f)}.
\end{equation}
It follows from \eqref{eq:4.3} that
\begin{equation}\label{eq:4.5}
 4pH(x,y)=4p(py^2\!+\!qy\!+\!r)
 =(2py\!+\!q)^2\!-\!(q^2\!-\!4pr)
 =(2py\!+\!q)^2\!-\!D.
\end{equation}
Substituting $x$ and $y$ in \eqref{eq:4.5} with $f$ and $g$ respectively, and combining this
with equation \eqref{eq:4.4}, we obtain
\[
 4p(f)H(f,g)=[2p(f)g+q(f)]^2-D(f)=w^2-D(f)=0.
\]
Hence $H(f,g)=0$, which in turn yields $F(f,g)=0$.

We should first verify that $g$ is nonconstant before dividing by $B_0(g)$. Suppose,
on the contrary, that $g$ is a constant, say $\gamma$. Since $F(f,g)=0$, then
$F(f,\gamma)=0$, that is,
\begin{equation}\label{eq:4.6}
 0=A_0(f)B_0(\gamma)-A_0(\gamma)B_0(f)
 =(B_0(\gamma)-A_0(\gamma))\,f^3+\sum_{k=0}^{2}C_k f^k,
\end{equation}
where all $C_k$, $k=0,1,2,$ are constants. By Lemma~\ref{lem:2.1}, this forces
$A_0(\gamma)=B_0(\gamma)$.

If $A_0(\gamma)=B_0(\gamma)\ne 0$, then substituting this back into the first equality on
the left of \eqref{eq:4.6} gives
\[
 (A_0(x)-B_0(x))\circ f=0,
\]
which leads to $A_0(x)-B_0(x)\equiv 0$, contradicting the assumption that $A_0$
and $B_0$ have no common zero.

Hence the only remaining possibility is $A_0(\gamma)=B_0(\gamma)=0$, which again
contradicts the assumption that $A_0$ and $B_0$ have no common zero.

Thus $g$ is nonconstant and consequently $B_0(g)\ne 0$. By the same argument,
$f$ is nonconstant and $B_0(f)\ne 0$. So $B_0(f)B_0(g)\ne 0$, we can divide $F(f,g)$
by it, obtaining $R(f)=R(g)$.

Combining \eqref{eq:4.1} with \eqref{eq:4.2} yields the identity
\[
 (x-y)H(x,y)=A_0(x)B_0(y)-A_0(y)B_0(x).
\]
Differentiating both sides with respect to $y$ and then setting $y=x$, we
obtain the polynomial
\begin{equation}\label{eq:4.7}
 G(x):=H(x,x)=A_0'(x)B_0(x)-A_0(x)B_0'(x)\not\equiv 0.
\end{equation}
The last polynomial is the numerator of $R'(x)$, and is not identically zero.
Indeed, if $R'(x)\equiv 0$, then $R$ is constant on a disk avoiding its poles. The
identity theorem makes $R$ constant everywhere. This is impossible because
$A_0,B_0$ are not constant multiples of each other.

We conclude that $f\ne g$. Indeed, if $f=g$, then noting that $H(f,g)=0$, we
get $H(f,f)=0$. However \eqref{eq:4.7} gives $G(x)\circ f=H(f,f)=0$, which forces
$G(x)=H(x,x)\equiv 0$, a contradiction.

Secondly we will show that $f,g$ share the set $S$ CM. The zeros of $R$ are
simple and exactly the elements of $A$, while its poles are simple and exactly
the elements of $B$. More explicitly, for $a\in A$ and $b\in B$, in their respective
neighborhoods, we obtain
\[
 R(z)=(z-a)U_a(z),\quad R(z)=\frac{V_b(z)}{z-b},
\]
where $U_a(z),V_b(z)$ are holomorphic, with $U_a(a)\ne 0$ and $V_b(b)\ne 0$. Thus a
zero of order $m$ of $h-a$ becomes a zero of order $m$ of $R(h)$, while a zero of
order $m$ of $h-b$ becomes a pole of order $m$ of $R(h)$. These statements can
apply to both $h=f$ and $h=g$, and since $R(\infty):=\lim_{z\to\infty}R(z)=1$, it
follows that $R(h)$ extends with value one at every pole of $h$, with no other
zeros or poles of $R(h)$.

Therefore equality $R(f)=R(g)$ gives, at every $z_0\in\C$,
\[
 w_f(A;z_0)=w_g(A;z_0),\quad w_f(B;z_0)=w_g(B;z_0),
\]
and adding these equalities using the disjoint union $S=A\cup B$ yields
\[
 w_f(S;z_0)=w_f(A;z_0)+w_f(B;z_0)=w_g(A;z_0)+w_g(B;z_0)=w_g(S;z_0),
\]
so $f,g$ share $S$ CM.

Conclusion: The pair $(f,g)$ consists of distinct nonconstant meromorphic
functions sharing $S$ CM, which shows that $S$ is not a unique range set for
meromorphic functions.
\end{proof}

\Needspace{5\baselineskip}
\section*{Funding}
The research was supported by the National Natural Science Foundation of
China under Grant Nos. 12471077 and 12171232.

\end{document}